\documentclass[reqno]{amsart}

    \usepackage{float}
    \usepackage{amsmath}
    \usepackage{graphicx}
    \usepackage{latexsym}
    \usepackage{amsfonts}
    \usepackage{amssymb}
    \usepackage{verbatim}
    \usepackage{color}
    \theoremstyle{plain}
\newtheorem{theorem}{Theorem}
\newtheorem{lemma}{Lemma}

\newtheorem{corollary}{Corollary}

\theoremstyle{definition}

\newtheorem{remark}{Remark}

\newtheorem*{remark*}{Remark}

    \makeatletter
    \@namedef{subjclassname@2020}{2020 Mathematics Subject Classification}
    \makeatother

\begin{document}
    \title[On diffusion approximation of critical branching processes ]
    {On diffusion approximation of critical branching processes with dependent immigration}
    
    \author[Sharipov]{Sadillo Sharipov}
    \address{V.I.Romanovskiy Institute of Mathematics, Uzbekistan Academy of Sciences, Tashkent, Uzbekistan}
    \email{sadi.sharipov@yahoo.com}

\begin{abstract}
We establish a diffusion approximation for a critical branching process with dependent immigration. More precisely, under the assumption that the immigration sequence is strictly stationary and ergodic, we prove that the appropriately rescaled process converges weakly in the Skorokhod topology to a diffusion process. Then we prove a functional limit theorem for a critical branching process with immigration in the more general case where the immigration sequence is dependent and not necessarily identically distributed. Our results extend the classical functional limit theorem of Wei and Winnicki (1989).
\end{abstract}


    \maketitle

\section{Introduction}
Let $\left(\Omega, \mathfrak{F}, \mathbf{P} \right)$ be a probability space. The random variables with which we deal are all defined on the same probability space. Let $\left\{{{\xi_{k,i}},k,i \geq 1} \right\}$ be an array of independent and identically
distributed (i.i.d.), non-negative and integer-valued random variables. Let $\left\{ {{\varepsilon_k},k \geq 1} \right\}$ be another sequence of non-negative and integer-valued random variables.

The branching process with immigration $\left\{X_{k},k \geq 0\right\}$ is defined by the following recursion
\begin{equation}\label{eq1}
X_{k}=\sum\limits_{i=1}^{X_{k-1}} {\xi_{k,i}}+{\varepsilon_{k}}, \ \  k \geq 1,	
\end{equation}
where we set $\sum_{i=1}^{0}:=0$
The initial value $X_{0}$ is assumed to be a non-negative, integer-valued and square-integrable random variable. In what follows, we always assume that the initial value $X_0$, the offspring array
$\{\xi_{k,i},\, k,i\geq 1\}$ and the immigration sequence
$\{\varepsilon_k,\, k\geq 1\}$ are mutually independent.

Let
$$ m:=\mathbf{E}\xi_{1,1}, \ \   \sigma^{2}:=\operatorname{Var}\left({\xi_{1,1}}\right), \ \ \lambda:=\mathbf{E}\varepsilon_{1},\ \ b^{2}:=\operatorname{Var}\left({\varepsilon_{1}}\right). $$

The process $X_{k}$ is said to be subcritical, critical, or supercritical depending on $m<1$, $m=1$, or $m>1$, respectively.
Throughout the paper, we consider the critical case.

The asymptotic behavior of the process defined by \eqref{eq1}
has been extensively studied in the literature. For instance,
in the case of i.i.d.\ immigration, Seneta~\cite{S70} proved
that $n^{-1}X_n$ converges in distribution to a gamma random
variable. It is worth to noting that this result was also proved
independently by Pakes~\cite{P71} and Formanov and Ibragimov~\cite{FI70}.
For a comprehensive discussion, we refer the reader to the recent review paper by Rahimov~\cite{R21}. We focus our attention on some results concerning branching processes with dependent immigration. Nagaev~\cite{N75} relaxed the i.i.d.\ assumption on the immigration sequence to the case of wide-sense stationary immigration with assumption that $\operatorname{cov}(\varepsilon_{1}, \varepsilon_{n}) \to 0$ as $n \to \infty$ and proved that Seneta's result remains valid. Later, Asadullin and Nagaev~\cite{AN82} considered both discrete and continuous time branching processes with immigration and showed that Seneta's result still remains true under the more general condition that there exists a random variable $\varepsilon$, such that
${n^{-1}}\mathbf{E}\left|{\sum\limits_{k=1}^n {\left({{\varepsilon_k}-\varepsilon }\right)}}\right| \to 0$  as $n \to \infty$. It is worth noting that neither dependence structure nor restriction on the distribution of the immigration sequence was imposed in~\cite{AN82}. 
Badalbaev and Zubkov~\cite{BZ83} established a more general
limit theorem for a class of processes that
includes branching processes with immigration. Their theorem
contains the results of~\cite{N75} and~\cite{AN82} as
special cases.
Guo and Zhang~\cite{GZ14} extended one of the functional
limit theorems of Rahimov~\cite{R07} to the case of
$(N-1)$-dependent immigration, where $N$ is a fixed integer such that
$N\geq 2$. A further extension to increasing immigration
satisfying a $\rho$-mixing condition was obtained
in~\cite{S24}. For related limit theorems under various
dependence assumptions on the immigration sequence,
we also refer the reader to~\cite{GS20,Kh17,LZ20,RS24,S23}.

In the case where the immigration variables are i.i.d. and both the offspring and immigration variables have finite second moments, Wei and Winnicki~\cite[Theorem~2.1]{WW89}
proved that the rescaled branching process
$\{n^{-1}X_{\lfloor nt\rfloor},t\geq 0\}$
converges weakly in the Skorokhod space $D[0,\infty)$
to a non-negative diffusion process starting from zero,
with drift coefficient $\lambda$ and diffusion
coefficient $\sigma\sqrt{x}$, $x\geq 0$. Here and in what follows, the symbol $\lfloor \cdot\rfloor$ denotes the lower integer part. It is natural to ask whether the functional limit theorem
of Wei and Winnicki~\cite{WW89} remains valid when the
immigration variables are allowed to be dependent. This question motivates us to study the validity of functional limit theorem for \eqref{eq1}. Recently, the author~\cite{S26} gave a positive
answer to this question for strictly stationary and ergodic
immigration under the additional assumption that the
immigration sequence satisfies the Maxwell--Woodroofe
condition. As our results demonstrate below, the functional limit theorem for the process~\eqref{eq1} holds without the Maxwell--Woodroofe condition. 

The first main purpose of the present paper is to extend the functional
limit theorem of Wei and Winnicki~\cite{WW89} to the case
of strictly stationary and ergodic immigration. It is worth noting that we do not  impose any mixing conditions or restrictions on the
rate of decay of the covariance function of the
immigration sequence. 
We then consider a more general case in which the
immigration sequence is not necessary 
identically distributed. In this case, we assume that
the sample mean of the immigration sequence converges
in $L^2$ to a positive constant $\widetilde{\lambda}$,
which determines the drift coefficient of the limiting
diffusion process. Let us specify the method used in our proofs.
It is worth noting that Wei and Winnicki used the method which is based on operator semigroup convergence theorems and strongly relies on the Markov property of the process \eqref{eq1}. This method was applied by Ethier and Kurtz \cite[Theorem~9.1.3]{EK86} to derive a functional limit theorem for a critical branching processes without immigration. It turns out that, this method is not appropriate in the context of dependent immigration, since the process \eqref{eq1} is no longer a Markov chain for the dependent immigration sequence. Therefore, in the proofs we will use  the method introduced by Isp\'any and Pap \cite{IP10}. Namely, the basic idea is to apply a limit theorem for random step processes towards a diffusion process. This method was used in series of papers \cite{BBP21}, \cite{BGMP24}, \cite{GMP23} and \cite{IP14} to derive some fluctuation limit theorems for process \eqref{eq1} and some models of branching processes as well. A detailed alternative proof was demonstrated by Barczy et al. \cite{BBP21}, who derived the result of Wei and Winnicki using limit theorems for random step processes
toward a diffusion process. Their proof serves as a useful basis for our analysis. Let us mention about recent results on functional limit theorems for \eqref{eq1}. Barczy and Bezd\'any~\cite{BB26a,BB26b}
established functional limit theorems for \eqref{eq1} with inhomogeneous immigration,
allowing the immigration variables to be dependent and not necessarily identically distributed.
For instance, the authors~\cite{BB26a} have shown that in the nearly
critical case, the limiting process can be expressed as
an integral functional of the weak limit of the rescaled
immigration process.
In a subsequent work~\cite{BB26b}, they obtained
a functional limit theorem with a deterministic limit
under some conditions on the means and mean absolute
deviations of the immigration variables.

The paper is organized as follows. In Section 2 we give our main results. Section 3
contains the proofs. For ease of reading, we include in the Appendix a functional limit theorem for sequences of martingale differences due to Isp\'any and Pap \cite{IP10}. 

We need some notations used throughout the paper. The symbols $\mathop{\to}\limits^{\mathbf{P}}$, $\mathop{\to}\limits^{\mathbf{L^{2}}}$, $\mathop{\to}\limits^{d}$ and $\mathop{\to}\limits^{\mathcal{D}}$ denote convergence in probability, convergence in mean square, convergence in distribution and the weak convergence of random functions in the space $D[0,\infty)$ endowed with $J_{1}$-topology, respectively. For a  random variable $V$ and $1\leq p<\infty$,
we write $\|V\|_p=(\mathbf{E}|V|^p)^{1/p}$. For a function $f:\mathbb{R}\to\mathbb{R}$, its positive
part will be denoted by $f^{+}$. For two sequences of positive real numbers
$\{a_n, n\geq 1\}$ and $\{b_n, n\geq 1\}$,
we write 
$a_n=o(b_n)$ if $\lim_{n\to\infty}a_n/b_n=0$, and
$a_n=O(b_n)$ if $\limsup_{n\to\infty}a_n/b_n<\infty$.
In all statements, we assume that $n\to\infty$ unless otherwise specified.

\section{Main results}

For each $n \geq 1$, we introduce the random process $Y_{n}=\left\{Y_{n}\left(t\right), t\geq 0\right\}$, defined by
$$ Y_{n}\left(t\right):=\frac{X_{\lfloor nt \rfloor}}{n},\ \ t \geq 0. $$

We are ready to formulate our results.
\begin{theorem}\label{thm1}
Let $\left\{X_{k}, k \geq 0 \right\}$ be a critical branching process with immigration and let $\mathbf{E}X_{0}^{2} \in (0,\infty)$, $\sigma^{2}\in \left(0,\infty\right)$, $\lambda \in \left(0, \infty\right)$ and $b^{2}\in \left(0, \infty\right)$.
Assume that the immigration sequence $\left\{{{\varepsilon_k},k\geq 1} \right\}$ is strictly stationary and ergodic.

Then
\begin{equation}\label{eq2}
 Y_{n} \xrightarrow{\mathcal{D}} Y,
\end{equation}
where the limit process $Y:=\left\{Y\left(t\right), t \geq 0 \right\}$ is the pathwise unique strong solution of the stochastic differential equation (SDE)
\begin{equation}\label{eq3}
 \mathrm{d}Y(t) = \lambda \mathrm{d}t+\sigma \sqrt{Y\left(t\right)^{+}} \mathrm{d} W\left(t\right)
\end{equation}
with initial condition $Y(0)=0$, where $\left\{W\left(t\right), t \geq 0 \right\}$ is a standard Wiener process.
\end{theorem}
\begin{remark} 
The limit process $\left\{Y(t), t \geq 0\right\}$ is called a squared Bessel process. It is known (see \cite{IW89}) that the SDE \eqref{eq3} admits a pathwise unique solution $\{Y^{(x)}(t), t \geq 0\}$
for each initial condition $Y^{(x)}(0)=x \in \mathbb{R}$. Furthermore, for
any $x\geq 0$, the corresponding solution
remains nonnegative almost surely, that is,
$Y^{(x)}(t)\geq 0$ a.s. for all $t\geq 0$. Thus, one may replace $Y(t)^{+}$ by $Y(t)$ under the square root in \eqref{eq3}.
\end{remark}

\begin{remark}
Theorem~1 extends
Theorem 2.1 of Wei and Winnicki \cite{WW89}
for critical branching processes with i.i.d. immigration
to the case of strictly stationary and ergodic immigration.
In Theorem 1, we do not impose any mixing conditions on the immigration sequence.
In particular, its covariance function need not converge
to zero as the lag tends to infinity.
\end{remark}
We now extend Theorem~1 by replacing the assumptions of strict stationarity and ergodicity with a more general condition that the immigration sequence is not necessary identically distributed.
\begin{theorem}\label{thm2}
Let $\left\{X_{k}, k \geq 0 \right\}$ be a critical branching process with immigration and let $\mathbf{E}X_{0}^{2}\in (0,\infty)$, $\sigma^{2}\in \left(0,\infty\right)$.
Assume that the immigration sequence $\left\{{{\varepsilon_k},k\geq 1} \right\}$ is not necessarily identically distributed such that there exists $\widetilde \lambda>0$,
\begin{equation}\label{eq4}
\frac{1}{n}\sum_{k=1}^{n}\varepsilon_k
\xrightarrow{\mathbf{L}^2} \widetilde \lambda.
\end{equation}
Then the convergence \eqref{eq2} remains valid where the limit process $Y$ is pathwise unique strong solution of the SDE
$$
\mathrm{d}Y(t)=\widetilde\lambda\,\mathrm{d}t
+\sigma\sqrt{Y(t)}\,\mathrm{d}W(t),
\qquad Y(0)=0.
$$
\end{theorem}
\begin{remark}
Theorem~\ref{thm2} contains Theorem~\ref{thm1} as a special case.
Indeed, under the assumptions of Theorem~\ref{thm1}, the mean
ergodic theorem implies \eqref{eq4} with
$\widetilde\lambda=\lambda$. It is worth noting that condition \eqref{eq4} can be formulated in terms
of the first and second moments of the immigration
sequence. Indeed, by putting
$\lambda_k:=\mathbf E\varepsilon_k$, $k\geq 1$, 
$\rho_{i,j}:=\operatorname{cov}(\varepsilon_i,\varepsilon_j)$ $i,j \geq 1$,
we note that condition \eqref{eq4} is equivalent to the following relations
$$
\frac{1}{n} \sum_{k=1}^n\lambda_k
\longrightarrow\widetilde\lambda,
\qquad
\frac{1}{n^2}\sum_{i=1}^n\sum_{j=1}^n \rho_{i,j}
\longrightarrow0.
$$
It is immediate from the identity
$$
\mathbf E\left(
\frac1n\sum_{k=1}^n\varepsilon_k
-\widetilde\lambda
\right)^2
=
\frac1{n^2}\sum_{i=1}^n\sum_{j=1}^n\rho_{i,j}
+
\left(
\frac1n\sum_{k=1}^n\lambda_k
-\widetilde\lambda
\right)^2.
$$
\end{remark}

We next show that the weak convergence established in
Theorem~1 also holds in quenched sense.
\begin{corollary}\label{cor:quenched}
Under the assumptions of Theorem~1, for
$\mathbf{P}$-almost each $\omega\in\Omega$,
$$
\mathcal{L}(Y_n\mid\mathcal{G})(\omega)
\xrightarrow{\mathcal{D}} \mathcal{L}(Y),
$$
where $\mathcal{G}=\sigma\{\varepsilon_k,k\geq 1\}$ and  $Y$ is the diffusion
process defined by \eqref{eq2} and
$\mathcal{L}(Y_n\mid\mathcal{G})$ denotes the regular
conditional distribution of $Y_n$ given $\mathcal{G}$.
\end{corollary}

As a direct consequence of Theorem~\ref{thm2}, we derive the following
result for wide-sense stationary immigration. In this case, $\rho_{i,j}=\rho(|i-j|)$, $i,j\geq 1$,
where
$\rho(n):=\operatorname{cov}(\varepsilon_1,\varepsilon_{1+n})$,
$n\geq 0$.
\begin{corollary}\label{cor:weak-stationarity}
Let $\{X_k,k\ge0\}$ be a critical branching process
with immigration satisfying $\mathbf E X_0^2<\infty$,
$\lambda\in(0,\infty)$, $b^2\in(0,\infty)$ and
$\sigma^2\in(0,\infty)$.
Assume that the immigration sequence
$\{\varepsilon_k,k\ge1\}$ is wide-sense stationary
with covariance function
$\rho(n)$, satisfying the condition
$$
\frac{1}{n}\sum_{i=1}^{n}|\rho(i)| \to 0.
$$
Then the conclusion of Theorem~1 remains true.
\end{corollary}

The total progeny is one of the important functionals associated with the process.
More generally, we consider sums of the form
$$
\sum_{k=0}^{n} f\!\left(Y_{n}\!\left(\frac{k}{n}\right)\right),
$$
where $f:[0,\infty)\to\mathbb{R}$ is a continuous function. Such functionals arise naturally in the derivation of asymptotic distributions of certain estimators.

\begin{corollary}\label{cor1}
Under the assumptions of Theorem~\ref{thm2}, for each continuous function
$f:[0,\infty)\to\mathbb R$,
$$
\frac{1}{n}\sum_{k=0}^{n} f\!\left(Y_n\!\left(\frac{k}{n}\right)\right)
\xrightarrow{\mathcal{D}}
\int_{0}^{1} f(Y(t))\,\mathrm{d}t.
$$
\end{corollary}

In particular, taking $f(x)=x^{\theta}$, $\theta > 0$, in Corollary~3, we obtain the following result.
\begin{corollary}\label{cor2}
Under the assumptions of Theorem~\ref{thm2}, we have for each
$\theta > 0$,
$$
\frac{1}{n^{\theta+1}}\sum_{i=0}^{n}X_{i}^{\theta} \xrightarrow{\mathcal{D}} \int_{0}^{1} Y^{\theta}(t)\,\mathrm{d}t.
$$
\end{corollary}


\section{Proofs }

Let $\{\mathfrak{F}_k,k\geq 0\}$ be the filtration defined by
$\mathfrak{F}_k:=\sigma\left\{X_0,(\xi_{\ell,i},\varepsilon_\ell):
1\leq\ell\leq k, i\geq 1\right\}$, $k\geq 1$ and $\mathfrak{F}_0:=\sigma\{X_0\}$.
For each $k,m\geq 1$, set
$\zeta_k:=\varepsilon_k-\lambda$,
$S_m:=\sum_{k=1}^{m}\zeta_k$, $S_0:=0$, and denote
\begin{equation}\label{eq5}
T_k:=\sum_{i=1}^{X_{k-1}}(\xi_{k,i}-1).
\end{equation}
By criticality and independence of $\{\xi_{k,i},i\geq 1\}$ from $\mathfrak{F}_{k-1}$, we have
\[
\mathbf{E}(T_k\mid\mathfrak{F}_{k-1})=0,
\qquad
\mathbf{E}(T_k^2\mid\mathfrak{F}_{k-1})
=\sigma^2X_{k-1}.
\]
Since $\mathbf{E}X_{k-1}<\infty$, it follows that
$\{T_k,k\geq 1\}$ is a square-integrable martingale
difference sequence with respect to the filtration
$\{\mathfrak{F}_k,k\geq 0\}$.

Iterating \eqref{eq1}, we obtain the representation
\begin{equation}\label{eq6}
X_m
=X_0+\sum_{k=1}^{m}T_k+\sum_{k=1}^{m}\varepsilon_k
=X_0+\sum_{k=1}^{m}T_k+S_m+\lambda m.
\end{equation}
For each $n\geq 1$, define the processes
$Z_n=\{Z_n(t),t\geq 0\}$ and $R_n=\{R_n(t),t\geq 0\}$ by
\begin{equation}\label{eq7}
Z_n(t):=\frac1n\left(X_0+\sum_{k=1}^{\lfloor nt\rfloor}T_k\right),
\qquad
R_n(t):=\frac{S_{\lfloor nt\rfloor}}n.
\end{equation}
Combining \eqref{eq6} and \eqref{eq7}, we get
\begin{equation}\label{eq8}
Y_n(t)=Z_n(t)+R_n(t)+\lambda\frac{\lfloor nt\rfloor}{n}, \ \ t\geq 0.
\end{equation}

The proof of Theorem~\ref{thm1} is organized as follows. We first prove that $Z_n$ converges weakly in $D[0,\infty) $ to the continuous diffusion process $\widetilde Y$ defined by \eqref{eq10}. We then use the locally uniform convergence of $R_n$ to zero and the representation
\eqref{eq8} to obtain the weak convergence of $Y_n$.

\begin{proof}[Proof of Theorem 1]
We first prove that
\begin{equation}\label{eq9}
Z_{n} \xrightarrow[]{\mathcal{D}} \widetilde Y,
\end{equation}
where the limit process $\widetilde Y=\{\widetilde Y\left(t\right), t \geq 0 \}$ is the pathwise unique strong solution of the SDE
\begin{equation}\label{eq10}
 \mathrm{d}\widetilde Y\left(t\right) = \sigma \sqrt{(\widetilde Y(t)+\lambda t)^{+}} \mathrm{d} W\left(t\right)
\end{equation}
with initial condition $\widetilde Y(0)=0$.

To verify the existence and uniqueness condition of Theorem A.1, let us consider the following SDE:
$$
\mathrm{d}V(t)=\lambda\mathrm{d}t+\sigma\sqrt{V(t)^+}\,\mathrm{d}W(t),
\qquad V^{(x)}(0)=x\in\mathbb R.
$$
Note that its coefficients are continuous and have at most linear growth, so a weak solution exists. Moreover, we have
$$
\left|\sigma\sqrt{v^+}-\sigma\sqrt{w^+}\right|^2
\le \sigma^2|v-w|,
\qquad v,w\in\mathbb R.
$$
Since the drift is constant and the diffusion
coefficient is H\"older continuous of order $1/2$,
the Yamada--Watanabe criterion
\cite[Theorem~1]{YW1971} yields pathwise uniqueness.
Hence, weak existence and pathwise uniqueness
imply strong existence and uniqueness in law
by the Yamada--Watanabe theorem
\cite[Proposition~1 and Corollary~1]{YW1971}.
We denote the resulting strong solution by $V^{(x)}$. Then the process $U^{(x)}(t)$ given by the following SDE:
$$
U^{(x)}(t):=V^{(x)}(t)-\lambda t
$$
satisfies the following SDE:
$$
\mathrm{d}U^{(x)}(t)
=\sigma\sqrt{(U^{(x)}(t)+\lambda t)^+}\,\mathrm{d}W(t),
\qquad U^{(x)}(0)=x.
$$
Conversely, adding $\lambda t$ to any solution of this equation produces a solution of the equation for $V^{(x) }$. Thus, the SDE associated with the functions $\beta$ and $\gamma$ has a unique weak solution for each initial value $x\in\mathbb R$. In what follows, we denote its solution with initial value zero by $\widetilde Y$.

To prove (9), we apply Theorem A.1 from the Appendix with
$U_{k}^{(n)}:=n^{-1}T_k$, $U_0^{(n)}:=n^{-1}X_{0}$, $\mathfrak{F}_{k-1}^{(n)}=\mathfrak{F}_{k-1}$, $k,n \geq 1$,
and with coefficient functions
$$
\beta(t,x):=0,
\ \
\gamma(t,x):=\sigma\sqrt{(x+\lambda t)^{+}},
\ \ t\geq 0,\ \  x\in \mathbb{R}.
$$
Then $\mathcal{U}^{(n)}=Z_{n}$, $n\geq 1$ and $\mathcal{U}=\widetilde{Y}$.

For each $n,k\geq 1$, we have
\[
\mathbf{E}\bigl((U_k^{(n)})^2\bigr)
=\frac{1}{n^2}\mathbf{E}(T_k^2)
=\frac{\sigma^2}{n^2}\mathbf{E}X_{k-1}<\infty.
\]
Moreover, since $\mathbf{E}X_0^2\in (0,\infty)$,
$U_0^{(n)}=n^{-1}X_0\xrightarrow{\mathbf{L}^2} 0$ and hence
in distribution.

We now verify conditions (a)--(c) of Theorem A.1, which can be expressed in the following forms: for each fixed $T>0$ as $n \to \infty$
\begin{equation}\label{eq11}
\sup_{t\in[0,T]}
\left|
\frac{1}{n}\sum_{k=1}^{\lfloor nt \rfloor}\mathbf{E}(T_k\mid \mathfrak{F}_{k-1})-0
\right|
\xrightarrow{\mathbf{P}} 0,
\end{equation}
\begin{equation}\label{eq12}
\sup_{t\in[0,T]}
\left|
\frac{1}{n^{2}}\sum_{k=1}^{\lfloor nt \rfloor}\mathbf{E}(T_{k}^{2}\mid \mathfrak{F}_{k-1})
-
\int_{0}^{t} \sigma^{2} \bigl(Z_{n}(s)+\lambda s\bigr)^{+}\,\mathrm{d}s
\right|
\xrightarrow{\mathbf{P}} 0,
\end{equation}
\begin{equation}\label{eq13}
\forall \theta > 0, \qquad
L_{n}(\theta):= \frac{1}{n^{2}}\sum_{k=1}^{\lfloor nT \rfloor}
\mathbf{E}\left(T_{k}^{2} \, \mathbf{1}{\{|T_{k}| > n\theta\}} \Big| \mathfrak{F}_{k-1} \right)
\xrightarrow{\mathbf{P}} 0,
\end{equation}
We begin with verifying condition \eqref{eq11}. Condition \eqref{eq11} holds trivially for each $T>0$. This follows from the fact that
$\left\{T_{k}, k\geq 1\right\}$ is a martingale difference sequence with respect to the filtration
$\left\{\mathfrak{F}_{k}, k\geq 0\right\}$.

We next prove \eqref{eq12}. It is easily verified that
$$
\frac1{n^2}\mathbf E(T_k^2\mid \mathfrak{F}_{k-1})
=
\frac{\sigma^2}{n^2}X_{k-1}.
$$
Hence, one has to show that for each fixed $T>0$
\begin{equation}\label{eq14}
\sup_{t\in[0,T]}
\left|
\frac{\sigma^2}{n^2}
\sum_{k=1}^{\lfloor nt\rfloor}X_{k-1}
-
\sigma^2\int_0^t(Z_n(s)+\lambda s)^+\,\mathrm{d}s
\right|
\xrightarrow{\mathbf P}0.
\end{equation}
Since $Y_n$ is constant on each interval $[j/n,(j+1)/n)$, 
$$
\int_{0}^{t} Y_n(s)\,\mathrm{d}s
=
\frac{1}{n^2}\sum_{k=1}^{\lfloor nt\rfloor}X_{k-1}
+
\frac{nt-\lfloor nt\rfloor}{n^2}X_{\lfloor nt\rfloor}.
$$
Consequently,
$$
\sup_{t\in[0,T]}
\left|
\frac1{n^2}\sum_{k=1}^{\lfloor nt\rfloor}X_{k-1}
-\int_0^tY_n(s)\,\mathrm{d}s
\right|
\le
\frac1{n^2}\max_{0\le j\le\lfloor nT\rfloor}X_j.
$$
Moreover, using the fact that $Y_n(s)\ge 0$ a.s. and the inequality
$|x^+-y^+|\le |x-y|$, $x,y\in\mathbb R$,
we obtain
$$
\begin{aligned}
\left|Y_n(s)-(Z_n(s)+\lambda s)^+\right|
&\le \left|Y_n(s)-Z_n(s)-\lambda s\right|\\
&=\left|
R_n(s)+\lambda\left(\frac{\lfloor ns\rfloor}{n}-s\right)
\right|\\
&\le |R_n(s)|+\frac{\lambda}{n}.
\end{aligned}
$$
Combining these estimates, we infer that
$$
\sup_{t\in[0,T]}
\left|
\frac{\sigma^2}{n^2}
\sum_{k=1}^{\lfloor nt\rfloor}X_{k-1}
-
\sigma^2\int_0^t(Z_n(s)+\lambda s)^+\,\mathrm{d}s
\right| $$
$$
\leq \sup_{t\in[0,T]}\left|
\frac{\sigma^2}{n^2}
\sum_{k=1}^{\lfloor nt\rfloor}X_{k-1}
-
\sigma^2\int_0^t Y_n(s)\,\mathrm{d}s
\right|
$$
$$+ \sup_{t\in[0,T]}\left| \sigma^2\int_0^t Y_n(s)\,\mathrm{d}s -\sigma^2\int_0^t(Z_n(s)+\lambda s)^+\,\mathrm{d}s\right|
$$
\begin{equation}\label{eq14*}
 \le
\frac{\sigma^2}{n^2}
\max_{0\le j\le\lfloor nT\rfloor}X_j
+\sigma^{2}T\sup_{s\in[0,T]}|R_n(s)|
+\frac{\sigma^2\lambda T}{n}.
\end{equation}
It remains to show that the first and the second terms of \eqref{eq14*} converge to zero in probability.

We show that 
\begin{equation}\label{eq15}
\frac{1}{n^2}
\max_{0\le j\le\lfloor nT\rfloor}X_j \xrightarrow{\mathbf{P}} 0.
\end{equation}
For this aim, we first note that $X_{k}$ is a submartingale with respect to the filtration $\{\mathfrak{F}_k,k\geq 0\}$. Indeed, by Lemma~1 and the non-negativity of the
immigration variables, one has
$$
\mathbf E(X_k\mid\mathfrak F_{k-1})
=
X_{k-1}+\mathbf E(\varepsilon_k\mid \mathfrak F_{k-1})
\ge X_{k-1}.
$$
Hence, by Doob’s maximal inequality, for each $\theta>0$ and $T>0$,
$$
\mathbf P\left(
\frac1{n^2}\max_{0\le j\le\lfloor nT\rfloor}X_j>\theta
\right)
\le
\frac{\mathbf{E} X_{\lfloor nT\rfloor}}{\theta n^2}
=
\frac{\mathbf{E} X_0+\lambda\lfloor nT\rfloor}{\theta n^2}
\longrightarrow 0,
$$
which proves \eqref{eq15}.

We are left to establish that for each fixed $T>0$
\begin{equation}\label{eq16}
\sup_{s\in[0,T]}|R_n(s)|  \xrightarrow{\mathbf{P}} 0.   
\end{equation}
In fact, one can establish a.s.  convergence rather than convergence in probability in \eqref{eq16}. 
Indeed, since variables $\zeta_{k}$, $k\geq 1$, are strictly stationary and ergodic then the Birkhoff Ergodic Theorem states that, as $m \to \infty$,
$$
\frac{S_m}{m}\longrightarrow0
\qquad\text{a.s.}
$$
This implies that for each fixed $T>0$,
\begin{equation}\label{eq16*}
\sup_{s\in[0,T]}|R_n(s)|
=
\frac1n\max_{0\le m\le\lfloor nT\rfloor}|S_m|
\longrightarrow 0
\qquad\text{a.s.}
\end{equation}
Hence, combining relations \eqref{eq14*}--\eqref{eq16}, we arrive at \eqref{eq14}, hence, \eqref{eq12} is proved. 

To complete the proof, it remains to  verify \eqref{eq13}. 
In fact, we shall establish the stronger convergence, that is,
\begin{equation}\label{eq17}
\forall \theta > 0, \qquad L_{n}(\theta) \xrightarrow{\mathbf{L^{1}}} 0.
\end{equation}
Let us first set $\eta_{k,i}:=\xi_{k,i}-1$, $k,i \geq 1$. To establish \eqref{eq17}, we use a truncated argument. For some $K>0$, define variables
$$
\eta_{k,i}^{(K)}
:=
\eta_{k,i}\mathbf 1{\{|\eta_{k,i}|\le K\}}
-\mathbf{E}\!\left(
\eta_{1,1}\mathbf 1{\{|\eta_{1,1}|\le K\}}
\right),
$$
$$
\widetilde \eta_{k,i}^{(K)}
:=
\eta_{k,i}\mathbf 1{\{|\eta_{k,i}|>K\}}
-\mathbf E\!\left(
\eta_{1,1}\mathbf 1{\{|\eta_{1,1}|>K\}}
\right),
$$
$$
T_k^{(K)}
:=\sum_{i=1}^{X_{k-1}}\eta_{k,i}^{(K)},
\qquad
\widetilde T_k^{(K)}
:=\sum_{i=1}^{X_{k-1}}\widetilde \eta_{k,i}^{(K)}.
$$
Then
$$
T_k=T_k^{(K)}+\widetilde T_k^{(K)}.
$$
Denote
$r_K:=
\mathbf E\!\left(
\eta_{1,1}^2\mathbf 1{\{|\eta_{1,1}|>K\}}
\right)$.
It follows from $\mathbf E \eta_{1,1}^2=\sigma^2\in (0,\infty)$ that $r_K\to 0$ as $K\to\infty$. Moreover,
$$
\mathbf E\!\left[
\bigl(\widetilde \eta_{1,1}^{(K)}\bigr)^2
\right]
=
\operatorname{Var}\!\left(
\eta_{1,1}\mathbf 1{\{|\eta_{1,1}|>K\}}
\right)
\le r_K.
$$
This implies the following bound
\begin{equation}\label{eq18}
\mathbf E\left(
\bigl(\widetilde T_k^{(K)}\bigr)^2
\mid\mathfrak F_{k-1}
\right)
\le r_KX_{k-1}.
\end{equation}
Further, let us denote $
\mu_{4,K}:=\mathbf{E}\left[\bigl(\eta_{1,1}^{(K)}\bigr)^4\right]
$.
Then, it is clear that
\begin{equation}\label{eq19}
\mathbf{E}\left[\bigl(\eta_{1,1}^{(K)}\bigr)^2\right]
=
\operatorname{Var}\left(
\eta_{1,1}\mathbf 1{\{|\eta_{1,1}|\le K\}}
\right)
\le\sigma^{2}.
\end{equation}
Combining the fourth-moment formula for sums of independent centered random variables together with \eqref{eq19} yields that
\begin{align}
\mathbf E\!\left(
\bigl(T_k^{(K)}\bigr)^4
\mid\mathfrak{F}_{k-1}
\right)
&=
\mu_{4,K}X_{k-1}
+
3X_{k-1}(X_{k-1}-1)
\left(
\mathbf E\!\left[\bigl(\eta_{1,1}^{(K)}\bigr)^2\right]
\right)^2 \notag\\
&\le
\mu_{4,K}X_{k-1}+3\sigma^{4}X_{k-1}^2.
\label{eq:fourth-moment}
\end{align}
We shall use the following inequality which is valid for ech
$x,y\in\mathbb R$ and $a>0$:
\begin{equation}\label{eq20}
(x+y)^2\mathbf{1}{\{|x+y|>a\}}
\le
2x^2\mathbf{1}{\{|x|>a/2\}}+4y^2
\le
\frac{8x^4}{a^2}+4y^2.
\end{equation}
Indeed, if $|x+y|>a$ and $|x|\le a/2$, then we get that
$|y|>a/2\ge |x|$, hence $(x+y)^2\le 4y^2$.
If $|x|>a/2$, the first inequality follows from
$(x+y)^2\le 2x^2+2y^2$.
The second inequality follows from the observation that
$
x^2\mathbf{1}{\{|x|>a/2\}}\le \frac{4x^4}{a^2}$.

Taking $x:=T_k^{(K)}$, $y:=\widetilde T_k^{(K)}$ and $a:=\theta n$ in \eqref{eq20}, by virtue of \eqref{eq18} and \eqref{eq:fourth-moment}, we obtain
$$
\begin{aligned}
\mathbf E\left(
T_k^2\mathbf{1}{\{|T_k|>\theta n\}}
\mid\mathfrak F_{k-1}
\right) 
&\le
\frac{8}{\theta^2n^2}
\mathbf E\left(
\bigl(T_k^{(K)}\bigr)^4
\mid\mathfrak F_{k-1}
\right)
+
4\mathbf E\left(
\bigl(\widetilde T_k^{(K)}\bigr)^2
\mid\mathfrak F_{k-1}
\right)\\
&\le
\frac{8\mu_{4,K}}{\theta^2 n^2}X_{k-1}
+\frac{24\sigma^4}{\theta^2 n^2}X_{k-1}^2
+4r_K X_{k-1}.
\end{aligned}
$$
Hence,
\begin{equation}\label{eq22}
\mathbf{E} L_n(\theta)
\le
\frac{8\mu_{4,K}}{\theta^2n^4}
\sum_{k=1}^{\lfloor nT \rfloor}\mathbf E X_{k-1}
+
\frac{24\sigma^4}{\theta^2n^4}
\sum_{k=1}^{\lfloor nT \rfloor}\mathbf E X_{k-1}^2+
\frac{4r_K}{n^2}
\sum_{k=1}^{\lfloor nT \rfloor}\mathbf E X_{k-1}.
\end{equation}
Using \eqref{eq28} and \eqref{eq29},
we note that, for each fixed $K$, the first two terms in the right-hand side of \eqref{eq22} tend to zero. Furthermore, for each fixed $T>0$,
$$
\frac1{n^2}\sum_{k=1}^{\lfloor nT \rfloor}\mathbf E X_{k-1}
=
\frac{\lfloor nT \rfloor \mathbf E X_0}{n^2}
+\frac{\lambda \lfloor nT \rfloor(\lfloor nT \rfloor-1)}{2n^2}
\longrightarrow\frac{\lambda T^2}{2}.
$$
It follows that
$$
\limsup_{n\to\infty}\mathbf E L_{n}(\theta)
\le 2\lambda T^{2}r_{K}.
$$
By letting $K\to\infty$, we infer that
$$
\mathbf{E} L_n(\theta)\longrightarrow0.
$$
Since $L_n(\theta)\geq 0$ a.s., this proves \eqref{eq17}, which in turn implies convergence
in probability. Thus, \eqref{eq13} holds.
Having verified conditions \eqref{eq11}--\eqref{eq13}, we conclude that
\eqref{eq9} follows from Theorem~A.1.

In order to prove (2), we first consider the processes $B_{n}=\{B_{n}(t), t \geq 0 \}$ and $B=\{B(t), t\geq 0 \}$ given by
$$
B_n(t):=R_n(t)+\lambda\frac{\lfloor nt\rfloor}{n},
\qquad
B(t):=\lambda t.
$$
By \eqref{eq16*}, for each fixed $T>0$,
$$
\sup_{t\in[0,T]}|B_n(t)-B(t)|
\le
\sup_{t\in[0,T]}|R_n(t)|+\frac{\lambda}{n}
\longrightarrow0
\qquad\text{a.s.}
$$
Thus, $B_n\to B$ locally uniformly a.s., and hence a.s., and therefore in probability,
in $D[0,\infty)$ equipped with the $J_1$-topology.
Since the function $B$ is deterministic, Slutsky’s theorem states that
$$
(Z_n,B_n)\xrightarrow{\mathcal{D}}  (\widetilde Y,B)
\qquad\text{in }
D[0,\infty)\times D[0,\infty).
$$
Here, it is worth noting that independence assumption of $Z_n$ and $B_n$ is not needed. Next, consider the map $\Phi: D[0,\infty)\times D[0,\infty) \to D[0,\infty)$ given by
$$
\Phi(f,g):=f+g.
$$
Due to the fact that convergence in the $J_1$-topology to a
continuous function implies locally uniform convergence, we may claim that the map $\Phi$ is continuous at each pair of continuous
functions. Therefore, combining the continuous mapping theorem (see, e.g., Billingsley~\cite[Theorem~2.7]{B99}) together with \eqref{eq8} implies that
$$
Y_n=Z_n+B_n
\xrightarrow[]{\mathcal{D}}
\widetilde Y+B=Y.
$$
By (10), the process $Y(t)=\widetilde Y(t)+\lambda t$
satisfies the SDE \eqref{eq3} with $Y(0)=0$. The existence and pathwise
uniqueness established above identify the process $Y$ with the
non-negative strong solution described in Remark~1.
This completes the proof of Theorem~1.
\end{proof}

\begin{proof}[Proof of Theorem~2]
The proof follows the same steps as that of Theorem~1.
We focus on the steps in which condition~\eqref{eq4}
replaces the assumptions of strict stationarity and
ergodicity of the immigration sequence.

For each $m\geq 1$, put
$$
\widetilde{S}_m:=
\sum_{k=1}^{m}(\varepsilon_k-\widetilde{\lambda}),
\qquad \widetilde{S}_0:=0.
$$
It follows from condition~\eqref{eq4} that
$\|\widetilde{S}_m\|_2=o(m)$.
Hence, by \eqref{eq6},
$$
\mathbf{E}X_m
=\mathbf{E}X_0+\widetilde{\lambda}m
+\mathbf{E}\widetilde{S}_m
=\widetilde{\lambda}m+o(m).
$$
Moreover, using Minkowski's inequality and by orthogonality
of martingale differences, we infer
$$
\begin{aligned}
\|X_m\|_2
&\leq \|X_0\|_2
+\left\|\sum_{k=1}^{m}T_k\right\|_2
+\|\widetilde{S}_m\|_2+\widetilde{\lambda}m\\
&=\|X_0\|_2
+\sigma\left(\sum_{k=1}^{m}\mathbf{E}X_{k-1}\right)^{1/2}
+\|\widetilde{S}_m\|_2+\widetilde{\lambda}m
=O(m).
\end{aligned}
$$
Thus, the moment bounds
\begin{equation}\label{eq30}
\mathbf{E}X_m=O(m),\qquad
\mathbf{E}X_m^2=O(m^2)
\end{equation}
remain valid.
For each $n\geq 1$ and $t\geq 0$, we define the process 
$$
\widetilde{R}_n(t):=
\frac{\widetilde{S}_{\lfloor nt\rfloor}}{n}.
$$
Then, similarly to \eqref{eq8}, we have
$$
Y_n(t)=Z_n(t)+\widetilde{R}_n(t)
+\widetilde{\lambda}\frac{\lfloor nt\rfloor}{n}.
$$
We show that, for each fixed $T>0$,
\begin{equation}\label{eq23}
\sup_{t\in[0,T]}|\widetilde{R}_n(t)|
\xrightarrow{\mathbf{L}^2}0.
\end{equation}
To this end, for each $n\geq 1$, $t\geq 0$, we consider the process $I_{n}=\{I_{n}(t), t\geq 0\}$ defined by
$$
I_n(t):=\frac{1}{n}
\sum_{k=1}^{\lfloor nt\rfloor}\varepsilon_k.
$$
By condition~\eqref{eq4}, for each fixed $t\geq 0$,
$$
I_n(t)\xrightarrow{\mathbf{L}^2}\widetilde{\lambda}t.
$$
Since $I_n$ is nondecreasing, for $t_j=jT/r$,
$j=0,\ldots,r$, we have
$$
\sup_{t\in[0,T]}|I_n(t)-\widetilde{\lambda}t|
\leq
\max_{0\leq j\leq r}
|I_n(t_j)-\widetilde{\lambda}t_j|
+\frac{\widetilde{\lambda}T}{r}.
$$
Hence,
$$
\left\|
\sup_{t\in[0,T]}|I_n(t)-\widetilde{\lambda}t|
\right\|_2
\leq
\left(
\sum_{j=0}^{r}
\|I_n(t_j)-\widetilde{\lambda}t_j\|_2^2
\right)^{1/2}
+\frac{\widetilde{\lambda}T}{r}.
$$
Letting first $n\to\infty$ and then $r\to\infty$,
and using the inequality
$$
\sup_{t\in[0,T]}|\widetilde{R}_n(t)|
\leq
\sup_{t\in[0,T]}|I_n(t)-\widetilde{\lambda}t|
+\frac{\widetilde{\lambda}}{n},
$$
we obtain \eqref{eq23}.

We now apply Theorem~A.1 with the same array of
random variables $U_{k}^{(n)}:=n^{-1}T_{k}$, where $\{T_{k}, k\geq 1\}$ is given by \eqref{eq5}, $U_{0}^{(n)}:=n^{-1}X_{0}$ and filtration $\{\mathfrak{F}_{k}, k\geq 0\}$ as in the proof of
Theorem~1, replacing $\lambda$ by $\widetilde{\lambda}$
in the diffusion coefficient
$$
\gamma(t,x):=
\sigma\sqrt{(x+\widetilde{\lambda}t)^+}.
$$
The existence and uniqueness argument remains unchanged.
Hence, with the above choice of $U_k^{(n)}=n^{-1}T_k$ for each $n,k\geq 1$,
verifying conditions (a)--(c) of Theorem~A.1 reduce to checking 
conditions \eqref{eq11}--\eqref{eq13}, respectively.

It is easily seen that condition~\eqref{eq11} holds trivally. Since $\{X_k,k\geq 1\}$ is
a nonnegative submartingale with respect to the filtration $\{\mathfrak{F}_{k},k\geq 0\}$ and $\mathbf{E}X_k=O(k)$,
Doob's maximal inequality yields \eqref{eq15}.
Consequently, the analogue of \eqref{eq14*}, together with
\eqref{eq23}, establishes the conditional variance
condition \eqref{eq12}.

We now turn to check condition \eqref{eq13}. Observe that the argument used to verify the conditional Lindeberg
condition~\eqref{eq13} in the proof of Theorem~1
remains valid without any modification.
Indeed, it relies only on the assumptions on the
offspring distribution, the independence of $\{\xi_{k,i}, i\geq 1\}$ from the
filtration $\mathfrak{F}_{k-1}$ and
the moment bounds \eqref{eq30}.

Therefore, according to Theorem~A.1 we claim that
$$
Z_n \xrightarrow[]{\mathcal{D}} \widetilde{Y},
$$
where $\widetilde{Y}$ is the pathwise unique strong
solution of the SDE
$$
\mathrm{d}\widetilde{Y}(t)
=\sigma\sqrt{(\widetilde{Y}(t)
+\widetilde{\lambda}t)^+}\,\mathrm{d}W(t),
\qquad \widetilde{Y}(0)=0.
$$
Finally, arguing as in the last part of the proof
of Theorem~1 and using \eqref{eq23}, we conclude
$$
Y_n \xrightarrow[]{\mathcal{D}}
\widetilde{Y}+\widetilde{\lambda}\,\cdot=:Y.
$$
The process $Y$ satisfies the asserted SDE. Theorem 2 is completely proved.
\end{proof}

\begin{proof}[Proof of Corollary 1]
Let us denote 
$
H:=\left(X_0,\{\xi_{k,i}, k,i\geq 1\}\right)$,
$\mu:=\mathcal L(H)$.
By recursion \eqref{eq1}, we can write
$Y_n=F_n(\{\varepsilon_{k}\}, H)$, where $F_n$ is
a measurable mapping.

For each deterministic sequence
$e=\{e_k, k\geq1\}$ of non-negative integers,
define
$$
Q_n(e,A):=
\int\mathbf1_A(F_n(e,h))\,\mu(dh),
\qquad
A\in\mathcal B(D[0,\infty)),
$$
where $\mathbf{1}_A$ denotes the indicator function of the set $A$.
Since $H$ is independent of $\mathcal G$,
$Q_n(\varepsilon,\cdot)$ is a version of the
regular conditional distribution of $Y_n$
given $\mathcal G$.

According to Birkhoff's Ergodic Theorem, there exists
an event $\Omega_0\in\mathcal G$ with
$\mathbf P(\Omega_0)=1$ such that, for every
$\omega\in\Omega_0$,
\[
\frac1n\sum_{k=1}^n\varepsilon_k(\omega)
\longrightarrow\lambda.
\]

Fix $\omega\in\Omega_0$ and put
$e_k:=\varepsilon_k(\omega)$, $k\geq1$.
Since the sequence $\{e_k, k\geq1\}$ is
deterministic, the above convergence also
holds in $L^2(\mu)$. Thus, condition
\eqref{eq4} is satisfied with
$\widetilde\lambda=\lambda$.
Applying now Theorem~2 to the branching process
with deterministic immigration $\{e_k,k\geq1\}$,
we obtain
$$
Q_n(e,\cdot)\xrightarrow[]{\mathcal{D}} \mathcal L(Y).
$$
This completes the proof.

\end{proof}

\begin{proof}[Proof of Corollary 2]
Due to the wide-sense stationarity of $ \{\varepsilon_{n} \}$,
we have
$$
\begin{aligned}
\mathbf E\left(
\frac{1}{n} \sum_{k=1}^n\varepsilon_k-\lambda
\right)^2
=\frac{1}{n^2}
\operatorname{Var}\left(\sum_{k=1}^n\varepsilon_k\right)
&=\frac{b^2}{n}
+\frac{2}{n^2}\sum_{i=1}^{n-1}(n-i)\rho(i) \\
&\le\frac{b^2}{n}
+\frac{2}{n}\sum_{i=1}^{n-1}|\rho(i)|.
\end{aligned}
$$
Hence, condition \eqref{eq4} holds with
$\widetilde\lambda=\lambda$.
The assertion now follows from Theorem~2.
\end{proof}

\begin{proof}[Proof of Corollary 3]
Let us extend the function $f$ to $\mathbb R$ by putting
$\bar f(x):=f(x^+)$, $x\in\mathbb R$.
Since $Y_n$ is constant on each interval
$[k/n,(k+1)/n)$, we have
$$
\frac1n\sum_{k=0}^{n}
f\left(Y_n\left(\frac{k}{n}\right)\right)
=
\int_{0}^{1}\bar f(Y_n(t))\,\mathrm{d}t
+\frac{1}{n} f(Y_n(1)).
$$
Consider the functional
$\Psi:D[0,\infty)\to\mathbb R$ defined by
$$
\Psi(x):=\int_{0}^{1}\bar f(x(t))\,\mathrm{d}t.
$$
Let $x_n\to x$ in the Skorokhod $J_1$-topology,
where $x\in C[0,\infty)$. Then $x_n$ converges
uniformly to $x$ on $[0,1]$. Since the function $\bar f$ is
uniformly continuous on compact sets, we obtain
$$
|\Psi(x_n)-\Psi(x)|
\leq \sup_{t\in[0,1]}
|\bar f(x_n(t))-\bar f(x(t))|
\longrightarrow 0.
$$
Thus, $\Psi$ is continuous at each function
$x\in C[0,\infty)$.

Due to the fact that $Y$ has continuous and nonnegative sample
paths almost surely, Theorem~2 and the continuous
mapping theorem yield
$$
\int_0^1\bar f(Y_n(t))\,\mathrm{d}t
\xrightarrow{d}
\int_0^1 f(Y(t))\,\mathrm{d}t.
$$
Moreover, by the continuous mapping theorem, we get
$
f(Y_n(1))\xrightarrow{d}f(Y(1))$,
which implies that
$
\frac{1}{n} f(Y_n(1))
\xrightarrow{\mathbf P}0$.
To conclude Corollary, it remains to apply Slutsky's theorem.
\end{proof}

\section{Funding}
No funding was received for conducting this study.

\section*{Appendix}
In the proofs we need the following result about convergence of random step
processes towards a diffusion process.
\setcounter{theorem}{0}
\renewcommand{\thetheorem}{A.\arabic{theorem}}
\begin{theorem}[Corollary 2.2 in~\cite{IP10}]
Let $\beta: [0,\infty)\times \mathbb{R} \to \mathbb{R}$ and $\gamma: [0,\infty)\times \mathbb{R} \to \mathbb{R}$ be continuous functions.
Assume that uniqueness in the sense of probability law holds for the SDE
\begin{equation}\label{eq35}
\mathrm{d}\mathcal{U}_{t}=\beta\left(t, \mathcal{U}_{t}\right)\mathrm{d}t+\gamma\left(t, \mathcal{U}_{t}\right)\mathrm{d}W\left(t\right), \ \ t \geq 0,
\end{equation}
with initial condition $\mathcal{U}_{0}=u_{0}$ for all $u_{0}\in \mathbb{R}$, where $W\left(t\right)$ is a standard Wiener
process. Let $\left\{\mathcal{U}_{t}, t \geq 0 \right\}$ be a solution of \eqref{eq35} with initial value $\mathcal{U}_{0}=0$.

For each $n \geq 1$, let $\left\{U_{k}^{\left(n\right)} \right\}$ be a sequence of real-valued random variables adapted to
a filtration $\left\{\mathfrak{F}_{k}^{\left(n\right)}, k \geq 0 \right\}$ such that $\mathbf{E}\left(U_{k}^{\left(n\right)} \right)^{2}<\infty$ for each $n,k \geq 1$. Let
$$ \mathcal{U}_{t}^{\left(n\right)}=\sum_{k=0}^{\lfloor nt\rfloor}U_{k}^{\left(n\right)}, \ \ t \geq 0,\ \ n \geq 1. $$
Suppose that $\mathcal{U}_0^{(n)}=U_0^{(n)}
\xrightarrow{\mathcal{D}} 0$ as $n\to\infty$
and that, for each $T>0$,
\begin{align*}
\text{(a)}\quad
&\sup_{t\in [0,T]} \left| \sum_{k=1}^{\lfloor nt\rfloor} \mathbf{E}\Bigl(U_{k}^{(n)} \big|\ \mathfrak{F}_{k-1}^{(n)} \Bigr)
- \int_{0}^{t} \beta\bigl(s, \mathcal{U}_{s}^{(n)}\bigr) \, \mathrm{d}s \right|
\xrightarrow{\mathbf{P}} 0, \\[6pt]
\text{(b)}\quad
&\sup_{t\in [0,T]} \left| \sum_{k=1}^{\lfloor nt\rfloor} \operatorname{Var}\Bigl(U_k^{(n)} \big|\ \mathfrak{F}_{k-1}^{(n)} \Bigr)
- \int_{0}^{t} \bigl(\gamma\bigl(s, \mathcal{U}_s^{(n)}\bigr)\bigr)^{2} \, \mathrm{d}s \right|
\xrightarrow{\mathbf{P}} 0, \\[8pt]
\text{(c)}\quad
&\sum_{k=1}^{\lfloor nT\rfloor} \mathbf{E} \left((U_{k}^{(n)})^{2} \mathbf{1}{\{|U_{k}^{(n)}| > \varepsilon\}}
|\ \mathfrak{F}_{k-1}^{(n)} \right)
\xrightarrow{\mathbf{P}} 0.
\end{align*}
Then
$$ \mathcal{U}^{\left(n\right)} \mathop{\to}\limits^{\mathcal{D}} \mathcal{U}, \ \ n\to \infty. $$
\end{theorem}

\begin{lemma}\label{lem3}
Let $\{X_k,k\geq 0\}$ be a critical branching process
with strictly stationary immigration. If
$\mathbf{E}X_0^2 \in (0,\infty)$, $\sigma^2\in (0,\infty)$ and
$b^2\in (0,\infty)$, then, for each $k\geq 1$,
$$
\mathbf{E}(X_k\mid\mathfrak{F}_{k-1})
=X_{k-1}+\mathbf{E}(\varepsilon_k\mid\mathfrak{F}_{k-1}),
$$
and
\begin{equation}\label{eq28}
\mathbf{E}X_k=\mathbf{E}X_0+\lambda k,
\end{equation}
\begin{equation}\label{eq29}
\mathbf{E}X_k^2=O(k^2).
\end{equation}
\end{lemma}

\begin{proof}
By criticality and independence of 
$\{\xi_{k,i},i\geq 1\}$ from $\mathfrak{F}_{k-1}$,
the first identity follows immediately from recursion \eqref{eq1}.
Using stationarity of the
immigration sequence, we obtain by induction that
$$
\mathbf{E}X_k=\mathbf{E}X_{k-1}+\lambda
=\mathbf{E}X_0+\lambda k.
$$
Recall that $\{T_{k},k\geq 1\}$ is a sequence of martingale differences, hence, by its orthogonality,
$$
\left\|\sum_{j=1}^{k}T_j\right\|_2^2
=\sigma^2\sum_{j=1}^{k}\mathbf{E}X_{j-1}
=O(k^2).
$$
Hence, by (6), Minkowski's inequality and stationarity
of the immigration sequence,
$$
\begin{aligned}
\|X_k\|_2
&\leq \|X_0\|_2
+\left\|\sum_{j=1}^{k}T_j\right\|_2
+\left\|\sum_{j=1}^{k}\varepsilon_j\right\|_2\\
&\leq \|X_0\|_2
+\left\|\sum_{j=1}^{k}T_j\right\|_2
+k\|\varepsilon_1\|_2
=O(k).
\end{aligned}
$$
This completes the proof.
\end{proof}

\appendix

\end{document}